\documentclass[11pt]{article}
\usepackage[margin=1in]{geometry}
\usepackage{amsmath,amssymb,amsthm,mathtools,bm,enumitem}
\usepackage{tikz}
\usepackage[colorlinks=true,linkcolor=blue,citecolor=blue,urlcolor=blue]{hyperref}

\newtheorem{theorem}{Theorem}
\newtheorem{conjecture}[theorem]{Conjecture}
\newtheorem{lemma}[theorem]{Lemma}
\newtheorem{corollary}[theorem]{Corollary}
\newtheorem{remark}[theorem]{Remark}

\theoremstyle{plain} \newcommand{\G}[2]{\genfrac{[}{]}{0pt}{}{#1}{#2}}  \newcommand{\F}{\mathcal F}  \newcommand{\ind}{\mathbf 1}  \newcommand{\Prb}{\mathbb P}

\begin{document}

\title{A proof of the Frankl--Tokushige product conjecture for $r$-cross-intersecting families of subspaces}

\title{A proof of the Frankl--Tokushige product conjecture for $r$-cross-intersecting families of subspaces}

\author{
Jiang-Chao Wan\footnote{School of Mathematics and Statistics, Hefei University, Hefei 230601, Anhui, P.R. China.
E-mail: \texttt{wanjc@stu.ahu.edu.cn}. Supported by Talent Research Fund Project of Hefei University (25RC02).}, ~~~
Yi Wang\footnote{School of Mathematical Sciences,
Anhui University, Hefei 230601, P.R. China.
E-mail: \texttt{wangy@ahu.edu.cn}.
Supported by National Natural Science Foundation of China (12571360, 12331012),
Excellent University Research and Innovation Team in Anhui Province (2024AH010002, 2025AHGXZK10041).}
}

\date{\today}

\maketitle
\begin{abstract}
Let $V$ be an $n$-dimensional vector space over the finite field $\mathbb F_q$.
Write $\G{V}{k}$ for the set of its $k$-dimensional subspaces and $\G{n}{k}$ for its cardinality.
Let $r\ge3$ and $n>k_1\ge\cdots\ge k_r\ge1$.
Families $\F_i\subseteq\G{V}{k_i}$ $(1\le i\le r)$ are $r$-cross-intersecting if $\bigcap_{i=1}^r F_i\ne\{0\}$ for every $F_i\in\F_i, 1\le i\le r$.
In this paper, we prove that if $(r-1)n\ge rk_1$ and $\mathcal{F}_1, \mathcal{F}_2, \ldots, \mathcal{F}_r$ are $r$-cross-intersecting, then
$$
\prod_{i=1}^r|\F_i|\le\prod_{i=1}^r\G{n-1}{k_i-1}.
$$
Equality holds if and only if there is a one-dimensional subspace $T\le V$ such that $\F_i=\{F\in\G{V}{k_i}:T\le F\}$ for every $i$.
Together with the two-family theorem of Suda and Tanaka,
this settles the product conjecture of Frankl and Tokushige for $r$-cross-intersecting families of subspaces.
When $k_1=\cdots=k_r$, the two theorems also confirm a recent conjecture of Shimizu and Tokushige.
Our proof uses singular value bounds for the inclusion and disjointness matrices and a sharp upper bound on the number of common transversals.
\end{abstract}



\section{Introduction}

The Erd\H{o}s--Ko--Rado theorem~\cite{EKR} is a fundamental result in extremal combinatorics. It states that, for $1\le k\le n/2$, a family of pairwise intersecting $k$-subsets of an $n$-element set has at most $\binom{n-1}{k-1}$ members.
The family of all $k$-subsets containing a fixed element attains this bound.
Since then, analogous intersection problems have been studied for subspaces of finite vector spaces~\cite{H,FW},
permutations in the symmetric group~\cite{FD,CK},
perfect matchings of complete graphs~\cite{Lindzey},
and many other objects.
For a more comprehensive overview of intersection problems,
see the surveys of Frankl and Tokushige~\cite{FT2016}
and Ellis~\cite{E}.

In this paper, we focus on the Frankl--Tokushige conjecture~\cite[Conjecture~8.1]{FT2016}, which concerns the maximum product of the sizes of $r$-cross-intersecting families of subspaces.
To state the conjecture, we first introduce some notation. Throughout this paper, we let $V$ be an $n$-dimensional vector space over the finite field $\mathbb F_q$,
where $q$ is a prime power.
For each integer $k$ with $0\le k\le n$,
write $\G{V}{k}$ for the set of all $k$-dimensional subspaces of $V$.
Its cardinality is the \emph{Gaussian binomial coefficient}$$\G{n}{k} = \prod_{i=0}^{k-1}\frac{q^{n-i}-1}{q^{k-i}-1}.$$
For integer indices, we set $\G{a}{b}=0$ when $a< b$.

Let $r\ge2$ and $n>k_1\ge\cdots\ge k_r\ge1$. Families $\F_i\subseteq\G{V}{k_i}$ $(1\le i\le r)$ are \emph{$r$-cross-intersecting} if $\bigcap_{i=1}^r F_i\ne\{0\}$ for every $F_i\in\F_i, 1\le i\le r$. In 2016, Frankl and Tokushige~\cite[Conjecture~8.1]{FT2016} proposed the following bound for subspaces.

\begin{conjecture}\label{FTmainConj}
Let $r\ge2$ and $n>k_1\ge\cdots\ge k_r\ge 1$.
If $(r-1)n\ge r k_1$ and the families $\F_i\subseteq\G{V}{k_i}$ are $r$-cross-intersecting, then
$$
\prod_{i=1}^r|\F_i|\le\prod_{i=1}^r\G{n-1}{k_i-1}.
$$
\end{conjecture}

For $r=2$, Conjecture~\ref{FTmainConj} is exactly the product bound in the two-family theorem of Suda and Tanaka~\cite[Theorem~1.1]{ST2014}. Equality holds if and only if the two families are full stars through a common one-dimensional subspace,
or $n=2k_1=2k_2$ and both families consist of all $k_1$-dimensional subspaces of a common hyperplane.

In the equal-dimensional case $k_1=\cdots=k_r=k$, Shimizu and Tokushige~\cite[Conjecture~2]{ST2026} recently formulated the corresponding product conjecture and proposed a characterization of all cases of equality.
For $r\ge3$ and $(r-1)n\ge rk$, their conjecture states that the product is at most $\bigl(\G{n-1}{k-1}\bigr)^r$,
with equality if and only if all $r$ families are the full star through the same one-dimensional subspace.
They proved both assertions when the codimension $n-k$ is sufficiently large in terms of $q$ and $r$~\cite[Theorem~4]{ST2026}.

For $r\ge3$, Cao, Lu, Lv and Wang~\cite[Theorem~1.1]{CLLW} proved the conjectured bound for $n\ge k_1+k_2+2$.
Wen and Lv~\cite[Theorem~1.1]{WL} obtained the same bound for $n\ge k_1+k_r+1$ when $q>2$ and for $n\ge k_1+k_r+2$ when $q=2$.
Recently, Li, Lv and Wen~\cite[Theorem~1.1]{LLW} proved a product theorem for $r$-cross $t$-intersecting families.
Taking $t=1$ gives the conjectured bound for $n\ge r(k_1+1)/(r-1)+1$, with equality if and only if the families are full stars through a common line.
We refer the reader to \cite{CLLW,WL,LLW} for more background and related results.


We now state our main result. Together with the two-family theorem of Suda and Tanaka~\cite[Theorem~1.1]{ST2014}, it settles the product conjecture of Frankl and Tokushige~\cite[Conjecture~8.1]{FT2016} and the recent conjecture of Shimizu and Tokushige~\cite[Conjecture~2]{ST2026}.

\begin{theorem}\label{maintheorem}
Let $r\ge 3$ and $n>k_1\ge\cdots\ge k_r\ge 1$.
If $(r-1)n\ge r k_1$ and the families $\F_i\subseteq\G{V}{k_i}$ are $r$-cross-intersecting,
then
\begin{equation}\label{maintheoremeq} \prod_{i=1}^r|\F_i|\le\prod_{i=1}^r\G{n-1}{k_i-1}.
\end{equation}
Equality holds if and only if there is a $T\in\G{V}{1}$ such that $\F_i=\{F\in\G{V}{k_i}:T\le F\}$ for every $i=1,\ldots,r$.
\end{theorem}

In Theorem~\ref{maintheorem},
the condition $(r-1)n\ge rk_1$ is optimal if only the largest dimension $k_1$ is fixed.
To see this, take $k_1=\cdots=k_r=k$ and let $\F_i=\G{V}{k}$ for every $i$.
Since the codimension of an intersection is at most the sum of the codimensions, every  $F_i\in\F_i$ satisfies
$$
\dim\!\left(\bigcap_{i=1}^r F_i\right) \ge n-r(n-k)=rk-(r-1)n.
$$
If $(r-1)n<rk$, the right-hand side is at least one, so the families are $r$-cross-intersecting.
Since $n>k$, the full level $\G{V}{k}$ strictly contains the star through any fixed one-dimensional subspace.
Consequently, the product of the sizes of the families strictly exceeds the bound stated in Theorem~\ref{maintheorem}.

The rest of this paper is organized as follows. The next section recalls the classical intersection and shadow theorems.
In Section~\ref{sec:operators}, we use the singular values of the inclusion and disjointness matrices to bound the product of the normalized sizes of any $r-2$ families under the hypotheses of Corollary~\ref{R2crossintersecting}. Section~\ref{TraceSection} bounds the
number of common transversals when each family is at least as large as a full star on its level.   
In Section~\ref{ProofSection}, we
use upper shadows and an induction on the number of families to prove the product bound and
determine the individual sizes at equality. The common transversal bound then gives the equality
case of Theorem~\ref{maintheorem}. 
We conclude this paper in Section~\ref{RemarkSection}.

\section{Preliminaries}\label{PreSection} 

In this section, we recall some classical intersection and shadow theorems for finite vector spaces.
We begin with the two-family theorem of Suda and Tanaka~\cite[Theorem~1.1]{ST2014}, whose product bound is precisely the $r=2$ case of Conjecture~\ref{FTmainConj}.

\begin{theorem}[{\cite{ST2014}}]\label{STtwofamilyThm}
Let $\mathcal A\subseteq\G{V}{k}$ and $\mathcal B\subseteq\G{V}{\ell}$ be cross-intersecting, where $k,\ell\ge1$.
If $n\ge2\max\{k,\ell\}$, then
$$
|\mathcal A|\,|\mathcal B|\le\G{n-1}{k-1}\,\G{n-1}{\ell-1}.
$$
Equality holds if and only if either there is a $T\in\G{V}{1}$ such that
$$\mathcal A=\{F\in\G{V}{k}:T\le F\},
\qquad
\mathcal B=\{F\in\G{V}{\ell}:T\le F\},$$
or $n=2k=2\ell$ and $\mathcal A=\mathcal B=\G{W}{k}$ for some $W\in\G{V}{n-1}$.
\end{theorem}

For $r\ge2$, a family $\F\subseteq\G{V}{k}$ is called \emph{$r$-wise intersecting} if $\bigcap_{i=1}^r F_i\ne\{0\}$ for every  $F_1,\ldots,F_r\in\F$, with repetitions allowed.
Chowdhury and Patk\'os~\cite[Theorem~1.5]{CP} proved the following Erd\H{o}s--Ko--Rado theorem for $r$-wise intersecting family of vector space.
It is the case of Theorem~\ref{maintheorem} in which all the families coincide.

\begin{theorem}[\cite{CP}]\label{CPrwiseintersectingthm}
Let $r\ge3$ and $n> k\ge 1$.
If $(r-1)n\ge rk$ and $\F\subseteq\G{V}{k}$ is $r$-wise intersecting, then
$$ |\F| \le\G{n-1}{k-1}.$$
Equality holds if and only if there is a $T\in\G{V}{1}$ such that $\F=\{F\in\G{V}{k}:T\le F\}$.
\end{theorem}

For $\mathcal A\subseteq\G{V}{k}$, its {\em upper shadow} on level $\ell\ge k$ and its {\em lower shadow} on level $\ell\le k$ are respectively \begin{align*}
\partial^+_\ell\mathcal A &=\{W\in\G{V}{\ell}:A\le W\text{ for some }A\in\mathcal A\},
\\
\partial^-_\ell\mathcal A &=\{W\in\G{V}{\ell}:W\le A\text{ for some }A\in\mathcal A\}.
\end{align*}
For real $x\ge k$, we write
$$
\G{x}{k}
=
\prod_{i=0}^{k-1}\frac{q^{x-i}-1}{q^{k-i}-1}.
$$
Chowdhury and Patk\'os~\cite[Theorem~1.4]{CP} proved the following vector space analog of a version of the Kruskal–Katona theorem due to Lov\'sz~\cite{Lovasz}.

\begin{theorem}[\cite{CP}]\label{CPlowerthm}
Let $n \ge k \ge 2$ and let $\mathcal A\subseteq\G{V}{k}$ be nonempty with $|\mathcal A|=\G{x}{k}$ for a real number $x\ge k$.
Then
$$
|\partial^-_{k-1}\mathcal A|\ge\G{x}{k-1}.
$$
Equality holds if and only if $x$ is an integer and $\mathcal A=\G{W}{k}$ for some $x$-dimensional subspace $W\le V$.
\end{theorem}

Let $V^*$ denote the dual space of $V$, that is,
$$V^*
=
\left\{f:V\to\mathbb F_q : f \text{ is } \mathbb F_q\text{-linear} \right\}.
$$
For a subspace $A\le V$, its \emph{annihilator} is the subspace of $V^*$ defined by
$$
A^\circ=\{\varphi\in V^*:\varphi(\bm{x})=0 \text{ for every }\bm{x}\in A\}.
$$
If $\dim A=k$, then $\dim A^\circ=n-k$.
Indeed, after extending a basis of $A$ to a basis of $V$, a functional in $A^\circ$ vanishes on the first $k$ basis vectors and may take arbitrary values on the remaining $n-k$.
We note that annihilation reverses inclusion:
if $F\le H$, then $H^\circ\le F^\circ$, since every functional that vanishes on $H$ also vanishes on $F$.
We identify $V$ with $V^{**}$ via the evaluation map, so that $(A^\circ)^\circ=A$ for every $A\le V$. 

By duality, Theorem~\ref{CPlowerthm} gives the following bound on upper shadows.
We shall use it to determine the equality case of Theorem~\ref{maintheorem}.

\begin{corollary}\label{Lovaszuppershadow}
Let $n>\ell>k \ge 1$.
If $\mathcal A\subseteq\G{V}{k}$ has size $\G{n-1}{k-1}$,
then
$$
|\partial^+_\ell\mathcal A|\ge\G{n-1}{\ell-1}.
$$
Equality holds if and only if there is a $T\in\G{V}{1}$ such that $\mathcal A=\{F\in\G{V}{k}:T\le F\}$.
\end{corollary}

\begin{proof} 
For $k\le j\le\ell$, let
$\mathcal A_j=\{H^\circ:H\in\partial^+_j\mathcal A\}$
and define $x_j\ge n-j$ by
$$
|\mathcal A_j|=|\partial^+_j\mathcal A|=\G{x_j}{n-j}.
$$
Since $|\mathcal A|=\G{n-1}{k-1}=\G{n-1}{n-k}$, we have $x_k=n-1$.

For $k\le j<\ell$, a $(j+1)$-space $H$ belongs to
$\partial^+_{j+1}\mathcal A$ if and only if it contains some
$F\in\partial^+_j\mathcal A$, since every $k$-space in $H$
extends to a $j$-space in $H$.
As $F\le H$ if and only if $H^\circ\le F^\circ$,
the map $H\mapsto H^\circ$ is a bijection from
$\partial^+_{j+1}\mathcal A$ onto
$\partial^-_{n-j-1}\mathcal A_j$.
Hence, $\mathcal A_{j+1}=\partial^-_{n-j-1}\mathcal A_j$.
By Theorem~\ref{CPlowerthm},
$$
\G{x_{j+1}}{n-j-1}
=|\mathcal A_{j+1}|
=|\partial^-_{n-j-1}\mathcal A_j|
\ge\G{x_j}{n-j-1}.
$$
Since $n-j-1\ge1$, the function $x\mapsto\G{x}{n-j-1}$
is strictly increasing, and hence $x_{j+1}\ge x_j$.
It follows that $n-1=x_k\le x_{k+1}\le\cdots\le x_\ell$.
Consequently,
$$
|\partial^+_\ell\mathcal A|
=\G{x_\ell}{n-\ell}
\ge\G{n-1}{n-\ell}
=\G{n-1}{\ell-1}.
$$

Suppose equality holds. 
Then $x_\ell=n-1$, which implies that $x_j=n-1$ for all $k\le j\le\ell$. 
In particular, 
$$
|\partial^-_{n-k-1}\mathcal A_k| =|\mathcal A_{k+1}|=\G{n-1}{n-k-1}.
$$ 
By the equality case of Theorem~\ref{CPlowerthm}, $\mathcal A_k=\G{W}{n-k}$ for some hyperplane $W$ of $V^*$. 
Let $T=W^\circ$. 
Then $\dim T=1$, and for every $F\in\G{V}{k}$, 
$$
F\in\mathcal A \quad\Longleftrightarrow\quad F^\circ\le W \quad\Longleftrightarrow\quad T\le F.
$$ 
Therefore, $\mathcal A=\{F\in\G{V}{k}:T\le F\}$. 
Conversely, if $\mathcal A=\{F\in\G{V}{k}:T\le F\}$ for some $T\in\G{V}{1}$, then we have 
$$
\partial^+_\ell\mathcal A=\{H\in\G{V}{\ell}:T\le H\},
$$ 
which gives $|\partial^+_\ell\mathcal A|=\G{n-1}{\ell-1}$. \end{proof}


\section{The inclusion and disjointness matrices}\label{sec:operators}


Frankl and Wilson~\cite{FW} obtained the bound in the $q$-Erd\H{o}s--Ko--Rado theorem for $t$-intersecting families by studying the spectral properties of the inclusion and disjointness matrices. 
Suda and Tanaka~\cite[Theorem~1.1]{ST2014} subsequently used a block diagonalization of these matrices in their semidefinite programming proof of the product bound for two cross-intersecting families of subspaces. 
In this section, we recall the relevant results from~\cite{FW,ST2014} and derive sharp bounds on the norms of these matrices acting on mean-zero vectors.

Set $\Omega_k=\G{V}{k}$ and $N_k=\G{n}{k}$ for $0\le k\le n$.
Write $\Omega=\bigcup_{k=0}^n\Omega_k$, where $\Omega_0$ consists of the zero subspace.
The rows and columns of a matrix in $\mathbb R^{\Omega\times\Omega}$ are indexed by the subspaces of $V$.
For $0\le k,\ell\le n$ and $A,B\in\Omega$, define the \emph{inclusion and disjointness matrices} $W_{k,\ell},\overline W_{\!k,\ell}\in\mathbb R^{\Omega\times\Omega}$ by
\begin{align*}
(W_{k,\ell})_{A,B}
&=
\begin{cases}
1 & \text{if } A\in\Omega_k,\ B\in\Omega_\ell,\ A\cap B\in\Omega_{\min\{k,\ell\}},
\\
0 & \text{otherwise},
\end{cases}
\\
(\overline W_{\!k,\ell})_{A,B}
&=
\begin{cases}
1 & \text{if } A\in\Omega_k,\ B\in\Omega_\ell,\ A\cap B\in\Omega_0,
\\ 0 & \text{otherwise}.
\end{cases}
\end{align*}
Thus, $W_{k,\ell}=W_{\ell,k}^{\mathsf T}$ and $\overline W_{\!k,\ell}=\overline W_{\!\ell,k}^{\mathsf T}$.
We identify $\mathbb R^{\Omega_k}$ with the subspace of $\mathbb R^\Omega$ supported on $\Omega_k$ by extending each function by zero.
Since $A,B\in\Omega_k$ satisfy $\dim(A\cap B)=k$ exactly when $A=B$, the matrix $W_{k,k}$ retains the coordinates on $\Omega_k$ and sets all other coordinates to zero.
For $\bm{f}\in\mathbb R^\Omega$, the difference $\bm{f}-W_{k,k}\bm{f}$ is orthogonal to $\mathbb R^{\Omega_k}$.
Thus $W_{k,k}$ is the orthogonal projection of $\mathbb R^{\Omega}$ onto $\mathbb R^{\Omega_k}$.

For $1\le k\le n/2$, the {\em $q$-Kneser graph} $qK_{n:k}$ has vertex set $\Omega_k$,
with distinct vertices $A$ and $B$ adjacent precisely when $A\cap B=\{0\}$.
Its adjacency matrix is the $\Omega_k\times\Omega_k$ block of $\overline W_{\!k,k}$.

For $\mathcal A\subseteq\Omega$,
let $\ind_{\mathcal A}\in\mathbb R^\Omega$ denote the vector whose entry at $A\in\Omega$ is $1$ if $A\in\mathcal A$ and $0$ otherwise.
If $\mathcal A\subseteq\Omega_k$, this vector is supported on $\Omega_k$ and hence belongs to the coordinate subspace $\mathbb R^{\Omega_k}\subseteq\mathbb R^\Omega$.
In particular, for $A\in\Omega$ with $\dim A=k$, the vector $\ind_{\{A\}}$ is the standard basis vector of $\mathbb R^{\Omega_k}$ indexed by $A$.

For $\bm{f}\in\mathbb R^\Omega$,
we write $\bm{f}(A)$ for the $A$-coordinate of a vector $\bm{f}$.
If $J$ is the all-ones matrix,
then $J_{k,\ell}=W_{k,k}JW_{\ell,\ell}=\ind_{\Omega_k}\ind_{\Omega_\ell}^{\mathsf T}$.
We use the Euclidean norm $\|\bm{f}\|^2=\bm{f}^{\mathsf T}\bm{f}$.
For $\bm{f}\in\mathbb R^{\Omega_k}$, its {\em mean} is $\ind_{\Omega_k}^{\mathsf T}\bm{f}/N_k$, and its {\em constant component} is $(\ind_{\Omega_k}^{\mathsf T}\bm{f}/N_k)\ind_{\Omega_k}$.


The following lemma summarizes the matrix identities of Frankl and Wilson~\cite[Section~4]{FW} and the orthogonal decomposition of Suda and Tanaka~\cite[Section~3]{ST2014}.

\begin{lemma}[\cite{ST2014,FW}]\label{FWkeylemma} Let $U_0=\mathbb R^{\Omega_0}$ and, for $1\le t\le\lfloor n/2\rfloor$,
let
$$
U_t=\{\bm{x}\in\mathbb R^{\Omega_t}: W_{t-1,t}\bm{x}=\bm{0}\}.
$$
\begin{enumerate}[label=\textup{(\arabic*)}]
	
\item \textup{\cite[Lemmas~3.1 and~3.2]{ST2014}}  For $0\le t\le\lfloor n/2\rfloor$, $0\le k\le n$, and $\bm{x}\in U_t$,
we have
$$
\|W_{k,t}\bm{x}\|^2 =q^{t(k-t)}\G{n-2t}{k-t}\|\bm{x}\|^2.
$$
In particular, $W_{k,t}\bm{x}=\bm{0}$ if $k<t$ or $k>n-t$.
\item \textup{\cite[Proposition~3.4]{ST2014}}
For each $0\le k\le n$, we have the orthogonal decomposition
$$
\mathbb R^{\Omega_k} =\bigoplus_{t=0}^{\min\{k,n-k\}}W_{k,t}U_t,
\qquad
\text{where}~W_{k,0}U_0
=\operatorname{span}\{\ind_{\Omega_k}\}.
$$

\item \textup{\cite[p.~231, Eqs.~(4.1) and~(4.2)]{FW}}
For $0\le k,\ell,t\le n$, we have
\begin{align}
W_{k,\ell}\overline W_{\!\ell,t}
&=
q^{t(\ell-k)}\G{n-k-t}{\ell-k}\overline W_{\!k,t} &&(k\le\ell), \label{FWeqs1}
\\ W_{k,\ell}W_{\ell,t}
&=\G{t-k}{\ell-k}W_{k,t}
&&(k\le\ell\le t).  \label{FWeqs2}
\end{align}

\item \textup{\cite[Lemma~3.3]{ST2014}}
For $0\le t\le\lfloor n/2\rfloor$, $0\le k,\ell\le n$, and $\bm{x}\in U_t$,
we have
$$
\overline W_{\!k,\ell}W_{\ell,t}\bm{x}
=
(-1)^t q^{\binom{t}{2}+k(\ell-t)} \G{n-k-t}{\ell-t}W_{k,t}\bm{x}.
$$
\end{enumerate} \end{lemma}


The number of $k$-spaces contained in a given $\ell$-space is $\G{\ell}{k}$, 
while the number of $\ell$-spaces disjoint from a given $k$-space is $q^{k\ell}\G{n-k}{\ell}$. Accordingly, we define the \emph{inclusion average} of $\bm{f}\in\mathbb R^{\Omega_k}$ and the \emph{disjointness average} of $\bm{g}\in\mathbb R^{\Omega_\ell}$ by 
$$
\frac{W_{\ell,k}\bm{f}}{\G{\ell}{k}} \quad (k\le\ell) 
\qquad\text{and}\qquad 
\frac{\overline W_{\!k,\ell}\bm{g}} {q^{k\ell}\G{n-k}{\ell}} \quad (k+\ell\le n),
$$ 
respectively. 
By symmetry, both averaging operators preserve the mean. 
Thus, if $\bm{f}$ and $\bm{g}$ have mean zero, the variances of their respective averages are \begin{equation}\label{matrixVariance} \frac{\bm{f}^{\mathsf T}W_{k,\ell}W_{\ell,k}\bm{f}} {N_\ell\G{\ell}{k}^{\,2}} 
\qquad \text{and} \qquad 
\frac{\bm{g}^{\mathsf T}\overline W_{\!\ell,k} \overline W_{\!k,\ell}\bm{g}} {N_k q^{2k\ell}\G{n-k}{\ell}^{\,2}}. 
\end{equation} 
More generally, each of these variances depends only on the mean-zero component of the corresponding input. 
To bound the variances in~\eqref{matrixVariance}, we establish the following result, which determines the squared operator norms of $W_{\ell,k}$ and $\overline W_{\!k,\ell}$ on the mean-zero subspaces of $\mathbb R^{\Omega_k}$ and $\mathbb R^{\Omega_\ell}$, respectively.

\begin{theorem}\label{IDmatricesmainthm}
Let $1\le k,\ell\le n$.
If $k\le\ell$ and $k<n$, then every $\bm{f}\in\mathbb R^{\Omega_k}$ with $\ind_{\Omega_k}^{\mathsf T}\bm{f}=0$ satisfies \begin{equation}\label{inclusionmatrix} \|W_{\ell,k}\bm{f}\|^2
\le q^{\ell-k}\G{\ell-1}{k-1}\G{n-k-1}{\ell-k}\|\bm{f}\|^2.
\end{equation}
If $k+\ell\le n$, then every $\bm{g}\in\mathbb R^{\Omega_\ell}$ with $\ind_{\Omega_\ell}^{\mathsf T}\bm{g}=0$ satisfies \begin{equation}\label{disjointnessmatrix} \|\overline W_{\!k,\ell}\bm{g}\|^2
\le
q^{2k\ell-k-\ell} \G{n-k-1}{\ell-1}\G{n-\ell-1}{k-1}\|\bm{g}\|^2. \end{equation}
Equality holds in the first inequality for every $\bm{f}\in W_{k,1}U_1$ and in the second if and only if $\bm{g}\in W_{\ell,1}U_1$.
\end{theorem}

\begin{proof}
By Lemma~\ref{FWkeylemma}\textup{(2)}, the mean-zero vectors $\bm{f}$ and $\bm{g}$ have orthogonal decompositions \begin{equation}\label{linearityequation} \bm{f}=\sum_{t=1}^{\min\{k,n-k\}}W_{k,t}\bm{f}_t, 
\qquad \bm{g}=\sum_{t=1}^{\min\{\ell,n-\ell\}}W_{\ell,t}\bm{g}_t, 
\end{equation} 
where $\bm{f}_t,\bm{g}_t\in U_t$ for the respective ranges of $t$.

We first give the proof of~\eqref{inclusionmatrix}.
Suppose that $k\le\ell$ and $k<n$, and put $d=\ell-k$. 
Transposing~\eqref{FWeqs2} gives $$ W_{\ell,k}W_{k,t}=\G{\ell-t}{d}W_{\ell,t} \qquad (0\le t\le k). $$ By Lemma~\ref{FWkeylemma}\textup{(1)} and \textup{(2)}, the vectors $W_{\ell,t}\bm{f}_t$ are pairwise orthogonal and vanish for $t>n-\ell$. Hence, 
\begin{align*} 
\|W_{\ell,k}\bm{f}\|^2 &=
\sum_t\G{\ell-t}{d}^{\!2}\|W_{\ell,t}\bm{f}_t\|^2\\&=
\sum_t q^{t(\ell-t)}\G{\ell-t}{d}^{\!2} \G{n-2t}{\ell-t}\|\bm{f}_t\|^2\\ 
&=
\sum_t q^{td}\G{\ell-t}{d}\G{n-k-t}{d} \|W_{k,t}\bm{f}_t\|^2, 
\end{align*} 
where in the last step we used  Lemma~\ref{FWkeylemma}\textup{(1)} and the identity 
$$\G{n-2t}{\ell-t}\G{\ell-t}{d} =\G{n-2t}{k-t}\G{n-k-t}{d}.$$ 
The recurrence $\G{a+1}{d}=q^d\G{a}{d}+\G{a}{d-1}$ shows that both $q^{td}\G{\ell-t}{d}$ and $\G{n-k-t}{d}$ are nonincreasing in $t$. 
So, the largest coefficient occurs at $t=1$, and~\eqref{linearityequation} gives $$ \|W_{\ell,k}\bm{f}\|^2 \le q^d\G{\ell-1}{d}\G{n-k-1}{d}\|\bm{f}\|^2. $$ Since $\G{\ell-1}{d}=\G{\ell-1}{k-1}$, this proves~\eqref{inclusionmatrix}, with equality for every $\bm{f}\in W_{k,1}U_1$.

We next prove~\eqref{disjointnessmatrix}.
Suppose that $k+\ell\le n$. 
For $1\le t\le\min\{\ell,n-\ell\}$, we apply Lemma~\ref{FWkeylemma}\textup{(4)} first with $(k,\ell)$ and then with $(\ell,k)$ to obtain \begin{equation}\label{eigenvaluelambdat1} \overline W_{\!\ell,k}\overline W_{\!k,\ell}W_{\ell,t}\bm{g}_t 
=
\lambda_t W_{\ell,t}\bm{g}_t, 
\end{equation} 
where \begin{equation}\label{eigenvaluelambdat2} \lambda_t 
=q^{2\binom{t}{2}+k(\ell-t)+\ell(k-t)} \G{n-k-t}{\ell-t}\G{n-\ell-t}{k-t}. 
\end{equation} 
In particular, $\lambda_t=0$ for $t>k$. 
For $1\le t\le\min\{k,\ell\}$, 
both Gaussian coefficients are positive. 
By the symmetry of the Gaussian coefficients, 
both can be written with lower index $n-k-\ell$ and hence are nonincreasing in $t$. 
Consequently, 
$$
\frac{\lambda_{t+1}}{\lambda_t} 
\le q^{2t-k-\ell}
<1 
\qquad (1\le t<\min\{k,\ell\}).
$$ 
It follows from~\eqref{linearityequation} and~\eqref{eigenvaluelambdat1} that 
$$
\|\overline W_{\!k,\ell}\bm{g}\|^2 =\bm{g}^{\mathsf T}\overline W_{\!\ell,k} \overline W_{\!k,\ell}\bm{g} =\sum_t\lambda_t\|W_{\ell,t}\bm{g}_t\|^2 \le\lambda_1\|\bm{g}\|^2,
$$ 
with equality if and only if $\bm{g}\in W_{\ell,1}U_1$. 
This shows~\eqref{disjointnessmatrix} by substituting $t=1$ in~\eqref{eigenvaluelambdat2}.
\end{proof}

To prove Theorem~\ref{maintheorem},
we shall need a uniform upper bound on the product of the normalized sizes of any $r-2$ families from an $r$-cross-intersecting families $\F_1,\ldots,\F_r$.

\begin{corollary}\label{R2crossintersecting}
Let $r\ge3$, $n>k_1\ge\cdots\ge k_r\ge1$, and let the nonempty families $\F_i\subseteq\Omega_{k_i}$ be $r$-cross-intersecting.
Write $m=n-k_1$ and $x_i=|\F_i|/\G{n-1}{k_i-1}$.
If $2k_1>n$ and $\prod_i x_i\ge1$,
then for every pair of distinct indices $s,t\in\{1,\ldots,r\}$, we have
$$
\prod_{i\ne s,t}x_i\le\G{n-2m}{1}.
$$
\end{corollary}

\begin{proof}
Fix distinct $s,t\in\{1,\ldots,r\}$ and choose $F_0\in\F_s$ and $G_0\in\F_t$ so that $h=\dim(F_0\cap G_0)$ is as small as possible. 
By $r$-cross-intersection, for every  $F_i\in\F_i$ $(i\ne s,t)$, there exists a $T\in\G{F_0\cap G_0}{1}$ contained in every $F_i$. For a fixed $T$, each $F_i$ containing $T$ corresponds to a $(k_i-1)$-dimensional subspace of the quotient space $V/T$. 
So, there are at most $\prod_{i\ne s,t}\G{n-1}{k_i-1}$ such tuples.
Summing over $T$ and using $\prod_i x_i\ge1$, 
we obtain 
\begin{equation}\label{partialeq} 
	\frac{1}{x_sx_t}
\le\prod_{i\ne s,t}x_i\le\G{h}{1}. 
\end{equation} 
Now, it suffices to show that $h\le n-2m$. 
Suppose to the contrary that $h>n-2m$. 
Since $n-2m=2k_1-n\ge1$, we have $h\ge2$, so~\eqref{partialeq} gives 
$$
\frac{1}{\sqrt{x_sx_t}} \le\sqrt{\G{h}{1}}<q^{h/2}\le q^{h-1}.
$$ 
For $u\in\{s,t\}$, write 
$$
\bm{g}_u
=\frac{W_{1,k_u}\ind_{\F_u}}{|\F_u|}, 
\qquad \bm{g}_u^0
=\bm{g}_u-\frac{\G{k_u}{1}}{N_1}\ind_{\Omega_1}.
$$ 
For $T\in\Omega_1$, the entry $\bm{g}_u(T)$ is the proportion of members of $\F_u$ containing $T$. Since each member contains $\G{k_u}{1}$ one-dimensional subspaces, 
we get $\bm{g}_u^0$ has mean zero. 
For any mean-zero unit vector $\bm{z}\in\mathbb R^{\Omega_1}$, Cauchy--Schwarz and~\eqref{inclusionmatrix} with $(k,\ell)=(1,k_u)$ give \begin{align*} \bigl(\bm{z}^{\mathsf T}\bm{g}_u^0\bigr)^2 &=\frac{\bigl(\ind_{\F_u}^{\mathsf T}W_{k_u,1}\bm{z}\bigr)^2} {|\F_u|^2} \le\frac{\|W_{k_u,1}\bm{z}\|^2}{|\F_u|}\\ &\le\frac{q^{k_u-1}\G{n-2}{k_u-1}}{|\F_u|} \le\frac{\G{n-1}{k_u-1}}{|\F_u|} =\frac{1}{x_u}, \end{align*} where the last inequality follows from the Gaussian recurrence. 
Maximizing over $\bm{z}$ gives $\|\bm{g}_u^0\|^2\le1/x_u$.

For $F$ and $G$ chosen independently and uniformly from $\F_s$ and $\F_t$, respectively, $\bm{g}_s^{\mathsf T}\bm{g}_t$ is the expected number of one-dimensional subspaces of $F\cap G$. Thus, by the choice of $h$ and Cauchy--Schwarz, we get  
\begin{align*} 
\G{h}{1} 
&\le
\bm{g}_s^{\mathsf T}\bm{g}_t 
=\frac{\G{k_s}{1}\G{k_t}{1}}{N_1} +(\bm{g}_s^0)^{\mathsf T}\bm{g}_t^0
\\ 
&\le
\frac{\G{k_s}{1}\G{k_t}{1}}{N_1} +\frac{1}{\sqrt{x_sx_t}} 
<
\frac{\G{k_s}{1}\G{k_t}{1}}{N_1}+q^{h-1}.
\end{align*} 
It follows that $$ 
q^{h-2}\le\G{h-1}{1}
=\G{h}{1}-q^{h-1}
<\frac{\G{k_s}{1}\G{k_t}{1}}{N_1}
<q^{k_s+k_t-n},
$$ 
where the last inequality follows from $\G{k_s}{1}/N_1<q^{k_s-n}$ and $\G{k_t}{1}<q^{k_t}$. 
Since the exponents are integers, we have 
$$ 
h-1\le k_s+k_t-n\le 2k_1-n=n-2m<h.
$$ 
So, $h=n-2m+1$ and $k_s=k_t=k_1$.

For every $F\in\F_s$ and $G\in\F_t$, 
we have 
$$
\dim(F^\circ\cap G^\circ) 
=n-\dim(F+G) 
=n-2k_1+\dim(F\cap G) \ge n-2k_1+h=1.
$$ 
Hence, $\{F^\circ:F\in\F_s\}$ and $\{G^\circ:G\in\F_t\}$ are cross-intersecting families of $m$-spaces in $V^*$.  
Since $2m<n$ and taking annihilators preserves cardinalities, Theorem~\ref{STtwofamilyThm} gives 
$
|\F_s|\,|\F_t|\le\G{n-1}{m-1}^{\!2}.
$ 
We deduce that 
$$
\frac{1}{\sqrt{x_sx_t}} 
\ge\frac{\G{n-1}{k_1-1}}{\G{n-1}{m-1}} 
=\frac{\G{n-1}{m}}{\G{n-1}{m-1}} 
=\frac{q^{k_1}-1}{q^m-1} >q^{k_1-m}=q^{h-1},
$$ 
where the strict inequality holds since $k_1>m$.  This contradicts the upper bound on $1/\sqrt{x_sx_t}$. 
Thus, $h\le n-2m$, and the result follows from~\eqref{partialeq}. 
\end{proof}


\section{A sharp bound for common transversals}\label{TraceSection}

A subspace $H$ is a \emph{common transversal} to families $\mathcal A_1,\ldots,\mathcal A_s$ if $H\cap A_1\cap\cdots\cap A_s\ne\{0\}$ for every  $A_i\in\mathcal A_i$, $1\le i\le s$.
If $\F_1,\ldots,\F_r$ are $r$-cross-intersecting, then every subspace containing a member of $\F_j$ is a common transversal to the other $r-1$ families.
The following theorem gives a sharp upper bound on the number of common transversals of a given dimension, which will be used in the proof of Theorem~\ref{maintheorem}.

\begin{theorem}\label{TransversalThm}
Let $s\ge2$ and $1\le k_1,\ldots,k_s,\ell<n$, with $\ell\le\sum_{i=1}^s(n-k_i)$.
For $1\le i\le s$, let $\mathcal A_i\subseteq\Omega_{k_i}$ be a family of size at least $\G{n-1}{k_i-1}$. 
If every member of $\mathcal B\subseteq\Omega_\ell$ is a common
transversal to $\mathcal A_1,\ldots,\mathcal A_s$, then  
\begin{equation}\label{TransversalThmeq}
|\mathcal B|\le\G{n-1}{\ell-1}.
\end{equation}
Equality holds if and only if there is a $T\in\G{V}{1}$ such that
$$
\mathcal A_i
=\{F\in\Omega_{k_i}:T\le F\}\quad(1\le i\le s),
\qquad
\mathcal B=\{H\in\Omega_\ell:T\le H\}.
$$
\end{theorem}

\begin{remark}
The condition on $\ell$ in Theorem~\ref{TransversalThm} is best possible for each fixed $k_1,\ldots,k_s$.
If $\ell>\sum_{i=1}^s(n-k_i)$, then for every $H\in\Omega_\ell$ and every $A_i\in\Omega_{k_i}$, we have
$$
\dim(H\cap A_1\cap\cdots\cap A_s)
\ge
\ell-\sum_{i=1}^s(n-k_i)>0.
$$
Thus, taking $\mathcal A_i=\Omega_{k_i}$ for every $i$, we obtain $\Omega_\ell$ as the family of all common transversals.
Since $\ell<n$, its size $\G{n}{\ell}$ is strictly greater than $\G{n-1}{\ell-1}$.
\end{remark}

We first introduce some notation that will be used in the proof of Theorem~\ref{TransversalThm} and in Section~\ref{ProofSection}. 
Fix integers $1\le m\le\ell<n$ and $1\le k\le n-m$.
For each nonempty family $\mathcal A\subseteq\Omega_k$, define its \emph{normalized trace vector} $\bm{t}_{\mathcal A}\in\mathbb R^{\Omega_\ell}$ by
$$
\bm{t}_{\mathcal A}
=\frac{\G{n-1}{k-1}\, W_{\ell,m}\overline W_{\!m,k}\ind_{\mathcal A}} {|\mathcal A|\,q^{m(k-1)} \G{\ell}{m}\G{n-m-1}{k-1}}.
$$
For a fixed $H\in\Omega_\ell$, the $H$-entry of $W_{\ell,m}\overline W_{\!m,k}\ind_{\mathcal A}$ counts the pairs $(A,M)\in\mathcal A\times\G{H}{m}$ with $A\cap M=\{0\}$. 
Thus, if $A$ and $M$ are chosen independently and uniformly from $\mathcal A$ and $\G{H}{m}$, respectively, 
then 
$$
\bm{t}_{\mathcal A}(H) =\frac{\G{n-1}{k-1}}{q^{m(k-1)}\G{n-m-1}{k-1}} \,\Prb(A\cap M=\{0\}).
$$ 
Since $M\le H$, we have $A\cap M=(A\cap H)\cap M$. Hence, the disjointness condition depends on $A$ only through its trace $A\cap H$.

To prove Theorem~\ref{TransversalThm}, we shall use the following second-moment estimate for a single family.

\begin{lemma}\label{TransversalThmLemma}
Let $1\le m\le\ell<n$, $1\le k\le n-m$, and let $\mathcal A\subseteq\Omega_k$ be nonempty.

\begin{enumerate}[label=\textup{(\arabic*)}] \item For $L=\G{\ell}{1}/\G{m}{1}$, we have \begin{equation}\label{TransversalThmLemmaEq1} \frac{L^2}{\G{n-1}{\ell-1}} \|\ind_{\Omega_\ell}-\bm{t}_{\mathcal A}\|^2 \le 1+\frac{N_1-\G{\ell}{1}}{N_1-\G{k}{1}}\left(\frac{\G{n-1}{k-1}}{|\mathcal A|}-1\right). \end{equation} 
Equality holds if and only if $\ind_{\mathcal A}\in W_{k,1}\mathbb R^{\Omega_1}$. 
If $\mathcal A=\{F\in\G{V}{k}:T\le F\}$ for some $T\in\G{V}{1}$, then \begin{equation}\label{TransversalThmLemmaEq2} \bm{t}_{\mathcal A} =\ind_{\Omega_\ell}-L^{-1}W_{\ell,1}\ind_{\{T\}}. \end{equation}

\item If $k\le\ell$, then $$ \frac{\G{n-1}{\ell-1}}{|\partial_\ell^+\mathcal A|} \le 1+\frac{N_1-\G{\ell}{1}}{N_1-\G{k}{1}}\left(\frac{\G{n-1}{k-1}}{|\mathcal A|}-1\right). $$ \end{enumerate}  
\end{lemma}

\begin{proof} 
Write 
$$
\bm{f}=\frac{\G{n-1}{k-1}}{|\mathcal A|}\ind_{\mathcal A}, 
\qquad
\bm{f}_0=\bm{f}-\frac{\G{k}{1}}{N_1}\ind_{\Omega_k}. 
$$ 
Since $\G{n-1}{k-1}/N_k=\G{k}{1}/N_1$, 
the vector $\bm{f}_0$ has mean zero and 
$$
\frac{\|\bm{f}_0\|^2}{\G{n-1}{k-1}} 
=\frac{\G{n-1}{k-1}}{|\mathcal A|}-\frac{\G{k}{1}}{N_1}.
$$

For part (1), let 
$$
M_k=\frac{W_{\ell,m}\overline W_{\!m,k}} {q^{m(k-1)}\G{n-m-1}{k-1}\G{\ell-1}{m-1}}.
$$ 
Since $\G{\ell}{m}=L\G{\ell-1}{m-1}$, we have $M_k\bm{f}=L\bm{t}_{\mathcal A}$. Transposing~\eqref{FWeqs1} and~\eqref{FWeqs2}, we obtain 
$$
M_kW_{k,1} 
=\frac{W_{\ell,m}(J_{m,1}-W_{m,1})}{\G{\ell-1}{m-1}}
=LJ_{\ell,1}-W_{\ell,1}.
$$ 
If $\mathcal A=\{F\in\G{V}{k}:T\le F\}$ for some $T\in\G{V}{1}$, 
then $\bm{f}=W_{k,1}\ind_{\{T\}}$, so the column indexed by $T$ gives~\eqref{TransversalThmLemmaEq2}.  
Averaging the columns of $M_kW_{k,1}=LJ_{\ell,1}-W_{\ell,1}$ over $T\in\Omega_1$ gives 
$$
\frac{\G{k}{1}}{N_1}M_k\ind_{\Omega_k} 
=\left(L-\frac{\G{\ell}{1}}{N_1}\right)\ind_{\Omega_\ell}.
$$ 
Hence, 
$$
L(\ind_{\Omega_\ell}-\bm{t}_{\mathcal A}) 
=\frac{\G{\ell}{1}}{N_1}\ind_{\Omega_\ell}-M_k\bm{f}_0.
$$ 
Both $\overline W_{\!m,k}\bm{f}_0$ and $M_k\bm{f}_0$ have mean zero, since the inclusion and disjointness matrices have constant column sums on their nonzero blocks. Applying~\eqref{inclusionmatrix} to $\overline W_{\!m,k}\bm{f}_0$ and then~\eqref{disjointnessmatrix} to $\bm{f}_0$, we obtain 
\begin{align*} 
\|M_k\bm{f}_0\|^2 
&\le 
q^{\ell-m} \frac{\G{n-m-1}{\ell-m}}{\G{\ell-1}{m-1}} \frac{\|\overline W_{\!m,k}\bm{f}_0\|^2} {q^{2m(k-1)}\G{n-m-1}{k-1}^{\,2}}\\ 
&\le 
q^{\ell-k} \frac{\G{n-m-1}{\ell-m}}{\G{\ell-1}{m-1}} \frac{\G{n-k-1}{m-1}}{\G{n-m-1}{k-1}}\|\bm{f}_0\|^2\\ 
&=
q^{\ell-k} \frac{\G{n-2}{\ell-1}}{\G{n-2}{k-1}}\|\bm{f}_0\|^2,\end{align*} 
where the two ratios in the second line simplify to $\G{n-2}{\ell-1}/\G{n-2}{m-1}$ and $\G{n-2}{m-1}/\G{n-2}{k-1}$, respectively. 
Since 
$$
\frac{q^{j-1}\G{n-2}{j-1}}{\G{n-1}{j-1}} 
=\frac{q^n-q^j}{q^n-q} 
=\frac{N_1-\G{j}{1}}{N_1-1} \qquad(1\le j<n), 
$$ 
it follows by orthogonality that 
\begin{align*} \frac{L^2\|\ind_{\Omega_\ell}-\bm{t}_{\mathcal A}\|^2} {\G{n-1}{\ell-1}} 
&=\frac{\G{\ell}{1}}{N_1} +\frac{\|M_k\bm{f}_0\|^2}{\G{n-1}{\ell-1}} 
\le\frac{\G{\ell}{1}}{N_1} +\frac{N_1-\G{\ell}{1}}{N_1-\G{k}{1}} \frac{\|\bm{f}_0\|^2}{\G{n-1}{k-1}}\\ 
&=1+\frac{N_1-\G{\ell}{1}}{N_1-\G{k}{1}} \left(\frac{\G{n-1}{k-1}}{|\mathcal A|}-1\right).
 \end{align*} 
This proves~\eqref{TransversalThmLemmaEq1}. 
Since $\ell<n$ and $m+k\le n$, the coefficient of $\|\overline W_{\!m,k}\bm f_0\|^2$ in the first norm bound is positive. 
Thus,  equality in~\eqref{TransversalThmLemmaEq1} requires equality in~\eqref{disjointnessmatrix}. 
By Theorem~\ref{IDmatricesmainthm}, this implies $\bm{f}_0\in W_{k,1}U_1$. 
Conversely, if $\bm{f}_0\in W_{k,1}U_1$, then $\overline W_{\!m,k}\bm{f}_0\in W_{m,1}U_1$ by Lemma~\ref{FWkeylemma}\textup{(4)}, so both norm bounds are attained. 
Since $W_{k,1}\mathbb R^{\Omega_1} =\operatorname{span}\{\ind_{\Omega_k}\}\oplus W_{k,1}U_1$, 
the condition on $\bm{f}_0$ is equivalent to $\ind_{\mathcal A}\in W_{k,1}\mathbb R^{\Omega_1}$.

We next prove part (2). Suppose that $k\le\ell$ and put $\bm{y}=W_{\ell,k}\bm{f}/\G{\ell-1}{k-1}$. The support of $\bm{y}$ is precisely $\partial_\ell^+\mathcal A$. 
Since $W_{\ell,k}\ind_{\Omega_k}=\G{\ell}{k}\ind_{\Omega_\ell}$ and $\G{\ell}{k}\G{k}{1}=\G{\ell}{1}\G{\ell-1}{k-1}$, we have $$ \bm{y}=\frac{\G{\ell}{1}}{N_1}\ind_{\Omega_\ell} +\frac{W_{\ell,k}\bm{f}_0}{\G{\ell-1}{k-1}}. $$ 
The second term has mean zero, so the entries of $\bm{y}$ sum to $\G{n-1}{\ell-1}$. By~\eqref{inclusionmatrix}, we have 
$$  \frac{\|W_{\ell,k}\bm{f}_0\|^2}{\G{\ell-1}{k-1}^{\,2}} 
\le 
q^{\ell-k} \frac{\G{n-k-1}{\ell-k}}{\G{\ell-1}{k-1}}\|\bm{f}_0\|^2 
=
q^{\ell-k} \frac{\G{n-2}{\ell-1}}{\G{n-2}{k-1}}\|\bm{f}_0\|^2.
$$ 
Applying Cauchy--Schwarz on the support of $\bm{y}$ and proceeding as in part~\textup{(1)}, we obtain 
\[
\frac{\G{n-1}{\ell-1}}{|\partial_\ell^+\mathcal A|} 
\le\frac{\|\bm{y}\|^2}{\G{n-1}{\ell-1}} 
\le 
1+\frac{N_1-\G{\ell}{1}}{N_1-\G{k}{1}} \left(\frac{\G{n-1}{k-1}}{|\mathcal A|}-1\right). 
\]
The proof is completed. 
\end{proof}


We next use Lemma~\ref{TransversalThmLemma} to obtain a sharp lower bound on the number of distinct intersections $X\cap Y$ with $X+Y=V$, where $X$ and $Y$ range over two given families of subspaces. 
The following lemma allows us to reduce the number of families in Theorem~\ref{TransversalThm} by one.

\begin{lemma}\label{TransversalPairLemma} 
Let $a,b$ be positive integers with $a+b\le n$, and let $\mathcal X\subseteq\Omega_{n-a}$ and $\mathcal Y\subseteq\Omega_{n-b}$ satisfy $|\mathcal X|\ge\G{n-1}{a}$ and $|\mathcal Y|\ge\G{n-1}{b}$. 
Write $$ \mathcal I=\{X\cap Y:X\in\mathcal X,\ Y\in\mathcal Y,\ X+Y=V\}. $$ Then 
\begin{equation}\label{TransversalThmeq1} |\mathcal I|\ge\G{n-1}{a+b}.
\end{equation} 
The inequality is strict if either size bound is strict. 
If $a+b<n$, equality holds in~\eqref{TransversalThmeq1} if and only if there is a $T\in\G{V}{1}$ such that 
$$
\mathcal X=\{F\in\G{V}{n-a}:T\le F\}, 
\qquad 
\mathcal Y=\{F\in\G{V}{n-b}:T\le F\}.
$$ 
\end{lemma}

\begin{proof} We apply Lemma~\ref{TransversalThmLemma}\textup{(1)} to $\mathcal Y$ with $(k,m,\ell)=(n-b,b,n-a)$, so that $L=\G{n-a}{1}/\G{b}{1}$. 
Since $|\mathcal Y|\ge\G{n-1}{b}$, we obtain 
$$
L^2\|\ind_{\Omega_{n-a}}-\bm{t}_{\mathcal Y}\|^2\le\G{n-1}{a},
$$ 
with strict inequality if $|\mathcal Y|>\G{n-1}{b}$.

Choose $X$ and $Y$ independently and uniformly from $\mathcal X$ and $\mathcal Y$, respectively. 
Since $\dim Y=n-b$, a $b$-space in $X$ disjoint from $Y$ exists if and only if $X+Y=V$. 
In this case $\dim(X\cap Y)=n-a-b$, and there are $q^{b(n-a-b)}$ such spaces, namely the complements of $X\cap Y$ in $X$. 
In the definition of $\bm t_{\mathcal Y}$ we have $\G{n-m-1}{k-1}=1$ and $m(k-1)-b(n-a-b)=b(a-1)$. Thus, by Cauchy--Schwarz, we get
\begin{align*} \frac{\G{n-1}{b}}{q^{b(a-1)}\G{n-a}{b}}\,\Prb(X+Y=V) 
&=
\frac{1}{|\mathcal X|} \sum_{H\in\mathcal X}\bm{t}_{\mathcal Y}(H) 
\ge 
1-\frac{\|\ind_{\Omega_{n-a}}-\bm{t}_{\mathcal Y}\|} {\sqrt{|\mathcal X|}}\\ 
&\ge 
1-\frac1L\sqrt{\frac{\G{n-1}{a}}{|\mathcal X|}} \ge 1-\frac1L.
\end{align*} 
The second inequality is strict if $|\mathcal Y|>\G{n-1}{b}$, and the last is strict if $|\mathcal X|>\G{n-1}{a}$.

If $a+b=n$, then $L=1$ and the right-hand side of \eqref{TransversalThmeq1} is zero. 
If either size bound is strict, the preceding estimate gives $\Prb(X+Y=V)>0$ and hence $|\mathcal I|=1$. 
This settles the case $a+b=n$.

Suppose now that $a+b<n$. 
Since 
$$
\G{n-a}{b}\left(1-\frac1L\right) =\G{n-a}{b}-\G{n-a-1}{b-1} =q^b\G{n-a-1}{b},
$$ 
we have 
$$ \Prb(X+Y=V)
\ge 
q^{ab}\frac{\G{n-a-1}{b}}{\G{n-1}{b}}.
$$ 
For each $J\in\Omega_{n-a-b}$, exactly $q^{ab}\G{a+b}{a}$ pairs $(X,Y)\in\Omega_{n-a}\times\Omega_{n-b}$ have intersection $J$. 
Indeed, there are $\G{a+b}{a}$ choices for the $a$-space $Y/J$ in $V/J$ and $q^{ab}$ choices for its complement $X/J$. 
Counting the pairs in $\mathcal X\times\mathcal Y$ with $X+Y=V$, we obtain 
\begin{align*} 
q^{ab}\G{a+b}{a}|\mathcal I| &
\ge 
|\mathcal X|\,|\mathcal Y|\,\Prb(X+Y=V)\\ 
&\ge 
q^{ab}\G{n-1}{a}\G{n-a-1}{b}\\ 
&=
q^{ab}\G{a+b}{a}\G{n-1}{a+b}. 
\end{align*} 
The last equality follows by counting pairs of nested subspaces of dimensions $a$ and $a+b$ in an $(n-1)$-space in two ways. 
This proves~\eqref{TransversalThmeq1} and its strict form.

Suppose that equality holds in~\eqref{TransversalThmeq1}. 
Then $|\mathcal X|=\G{n-1}{a}$, $|\mathcal Y|=\G{n-1}{b}$, and equality holds throughout the last display. 
Each intersection contributes at most $q^{ab}\G{a+b}{a}$ pairs, so equality in their sum forces equality for each intersection. 
So, for each $J\in\mathcal I$, all $q^{ab}\G{a+b}{a}$ pairs with intersection $J$ belong to $\mathcal X\times\mathcal Y$. 
Since every $b$-space in $V/J$ has an $a$-dimensional complement and conversely, we obtain 
$$
\partial^+_{n-a}\mathcal I\subseteq\mathcal X, 
\qquad
\partial^+_{n-b}\mathcal I\subseteq\mathcal Y.
$$ 
By Corollary~\ref{Lovaszuppershadow}, 
$$
\G{n-1}{a}\le|\partial^+_{n-a}\mathcal I| 
\le
|\mathcal X|=\G{n-1}{a}.
$$ 
By the equality case of the corollary, there is a $T\in\G{V}{1}$ such that $\mathcal I=\{J\in\G{V}{n-a-b}:T\le J\}$. 
Its upper shadows on levels $n-a$ and $n-b$ have sizes $\G{n-1}{a}$ and $\G{n-1}{b}$, respectively. 
So, both inclusions are equalities, and 
$$
\mathcal X=\{F\in\G{V}{n-a}:T\le F\}, 
\qquad 
\mathcal Y=\{F\in\G{V}{n-b}:T\le F\}.
$$ 
Conversely, for these two families, every member of $\mathcal I$ contains $T$. 
For each $J\in\Omega_{n-a-b}$ containing $T$, all $q^{ab}\G{a+b}{a}$ pairs with intersection $J$ belong to $\mathcal X\times\mathcal Y$. 
Therefore, $\mathcal I$ consists of all $(n-a-b)$-spaces containing $T$, giving equality in~\eqref{TransversalThmeq1}, as desired. 
\end{proof}

We are now ready to prove Theorem~\ref{TransversalThm}.

\begin{proof}[Proof of Theorem~\ref{TransversalThm}] 
We prove~\eqref{TransversalThmeq} for $s\ge1$ by induction on $s$ and determine the equality case for $s\ge2$. 
It suffices to consider the case $|\mathcal B|\ge\G{n-1}{\ell-1}$. 
By Lemma~\ref{TransversalThmLemma}\textup{(2)} with $m=1$, we have 
$$
|\partial^+_{n-a}\mathcal A_i|
\ge\G{n-1}{a} \qquad(1\le i\le s,\ 1\le a\le n-k_i).
$$ 
Suppose first that $s=1$. Then $k_1\le n-\ell$. If $|\mathcal B|>\G{n-1}{\ell-1}=\G{n-1}{n-\ell}$, then the strict inequality in Lemma~\ref{TransversalPairLemma} with $(a,b)=(\ell,n-\ell)$ gives $X\in\partial^+_{n-\ell}\mathcal A_1$ and $H\in\mathcal B$ such that $X+H=V$. 
Since $\dim X+\dim H=n$, we have $X\cap H=\{0\}$,  contradicting the cross-intersection of $\partial^+_{n-\ell}\mathcal A_1$ and $\mathcal B$.

Now, let $s\ge2$ and suppose that~\eqref{TransversalThmeq} holds for $s-1$ families. 
For $\ell=1$, we fix $T\in\mathcal B$. 
By the definition of a common transversal, $T$ is contained in every member of each $\mathcal A_i$, 
and the size assumptions give 
$$ 
\mathcal A_i=\{F\in\G{V}{k_i}:T\le F\} \qquad(1\le i\le s).
$$ 
Since $k_1<n$, the intersection of all members of $\mathcal A_1$ is $T$, and hence $\mathcal B=\{T\}$.

Suppose that $\ell\ge2$. 
Fix $1\le i\le s$ and write $a=\min\{n-k_i,\ell-1\}$. 
Since $s\ge2$ and $\ell\le\sum_{j=1}^s(n-k_j)$, we have 
$$
1\le\ell-a=\max\{1,\ell-(n-k_i)\} 
\le\sum_{j\ne i}(n-k_j).
$$ 
Consider the family 
$$
\mathcal I=\{X\cap H:X\in\partial^+_{n-a}\mathcal A_i,\ H\in\mathcal B,\ X+H=V\}.
$$ 
Each member of $\mathcal I$ has dimension $\ell-a$. 
For $X\cap H\in\mathcal I$, choose $A_i\in\mathcal A_i$ with $A_i\le X$. 
Then, for every $A_j\in\mathcal A_j$ $(j\ne i)$, we have $$ \{0\}\ne H\cap\bigcap_{j=1}^s A_j \le (X\cap H)\cap\bigcap_{j\ne i}A_j. $$ 
So,  $\mathcal I$ is a family of common transversals to the $s-1$ families $\mathcal A_j$ $(j\ne i)$. 
Applying Lemma~\ref{TransversalPairLemma} with $b=n-\ell$ and the induction hypothesis, we obtain $$
\G{n-1}{n-\ell+a} \le|\mathcal I| \le\G{n-1}{\ell-a-1} 
=\G{n-1}{n-\ell+a}.
$$ 
The equality in~\eqref{TransversalThmeq1} follows.
Since $a+n-\ell<n$, the equality case of Lemma~\ref{TransversalPairLemma} gives a $T\in\G{V}{1}$ such that 
$$
\partial^+_{n-a}\mathcal A_i 
=\{X\in\G{V}{n-a}:T\le X\}, \qquad \mathcal B
=\{H\in\G{V}{\ell}:T\le H\}.
$$ 
For each $A\in\mathcal A_i$, every $(n-a)$-space containing $A$ contains $T$. 
Since $n-a<n$, the intersection of all these spaces is $A$, so $T\le A$. 
It follows from $|\mathcal A_i|\ge\G{n-1}{k_i-1}$ that 
$$
\mathcal A_i=\{F\in\G{V}{k_i}:T\le F\}.
$$ Moreover, since $\ell<n$, we have $T=\bigcap_{H\in\mathcal B}H$, which implies that  $T$ is independent of $i$. 
As $i$ was arbitrary, all the families have the stated form and $|\mathcal B|=\G{n-1}{\ell-1}$. 
Conversely, for the families in the statement, every intersection $H\cap A_1\cap\cdots\cap A_s$ with $H\in\mathcal B$ and $A_i\in\mathcal A_i$ $(1\le i\le s)$ contains $T$. 
Also, the map $H\mapsto H/T$ is a bijection from $\mathcal B$ onto $\G{V/T}{\ell-1}$, which implies  $|\mathcal B|=\G{n-1}{\ell-1}$. 
The proof is completed.
\end{proof}


\section{Proof of Theorem~\ref{maintheorem}}\label{ProofSection}

This section is devoted to proving Theorem~\ref{maintheorem}. We begin with the following lemma.

\begin{lemma}\label{traceweightlemma}
Let $s\ge2$ and $1\le k_1,\ldots,k_s<n$, and let $K=\max_{1\le i\le s}k_i$.
Suppose that $sK\le(s-1)n$ and that the nonempty families $\mathcal A_i\subseteq\Omega_{k_i}$ are $s$-cross-intersecting.
For $1\le i\le s$, write $x_i=|\mathcal A_i|/\G{n-1}{k_i-1}$. Then \begin{equation}\label{traceweightlemmaeq1} \prod_{i=1}^s x_i\le1. 
\end{equation}
Equality holds if and only if $x_1=\cdots=x_s=1$.
\end{lemma}

\begin{proof}
We prove the assertion by induction on $s$. 
For $s=2$, the assertion follows from Theorem~\ref{STtwofamilyThm}, since $2K\le n$ and $\G{n-1}{k_i}=\G{n-1}{k_i-1}$ when $n=2k_i$.

Assume the assertion for $s$ families, where $s\ge2$, and consider $s+1$ families satisfying the hypotheses.
Suppose that $\prod_i x_i\ge1$ and relabel the families so that $x_1\ge\cdots\ge x_{s+1}$. Write $b=(x_1\cdots x_s)^{1/s}$. 
Since $1\le b^s x_{s+1}\le b^{s+1}$, we have $b\ge1$, with equality only if all $x_i=1$. 
We now suppose $b>1$.

Write $m=n-K$ and $h=sm$, where $K=\max_i k_i$. Then $K\le h$. 
Since $\mathcal A_{s+1}$ is nonempty, the first $s$ families are $s$-cross-intersecting. 
If $h\ge n$, then $sK\le(s-1)n$, so induction gives $b^s\le1$, a contradiction. 
Hence $n>sm\ge2m$. 
Since $2K>n$, we may apply Corollary~\ref{R2crossintersecting} with largest dimension $K$, omitting the families now indexed by $s$ and $s+1$. 
Thus, 
$$
b^{s-1}\le\frac{b^s}{x_s}\le\G{n-2m}{1}\le q^{h-m}-1, 
$$
where we used $x_s\le b$ and $n\le h+m$. 
In particular, we have $b<q^m$.

Let $\mathcal S=\partial_h^+\mathcal A_{s+1}$ and $L=\G{h}{1}/\G{m}{1}=\sum_{j=0}^{s-1}q^{jm}$. 
Fix $W\in\mathcal S$ and $T\in\G{W}{1}$. Independently for each $i\le s$, choose $(F_i,M_i)$ uniformly from the pairs in $\Omega_{k_i}\times\G{W}{m}$ with $F_i\cap M_i=\{0\}$. 
We claim that \begin{equation}\label{traceweightlemmaeq2} 
b^s\prod_{i=1}^s\frac{\bm{t}_{\mathcal A_i}(W)}{1-L^{-1}} 
=
\frac{\Prb(F_i\in\mathcal A_i\text{ for all }i)} {\Prb(T\le F_i\text{ for all }i)}\le1.
 \end{equation} 
There are $\G{h}{m}q^{mk_i}\G{n-m}{k_i}$ admissible pairs $(F_i,M_i)$. 
Dividing the pair count in the definition of $\bm t_{\mathcal A_i}(W)$ by this number gives 
\[ \Prb(F_i\in\mathcal A_i)=c_i x_i\,\bm t_{\mathcal A_i}(W), 
\qquad
c_i=q^{-m}\frac{\G{n-m-1}{k_i-1}}{\G{n-m}{k_i}}>0. \] 
For the full star through $T$, \eqref{TransversalThmLemmaEq2} gives $\Prb(T\le F_i)=c_i(1-L^{-1})>0$. 
Independence now gives the equality in~\eqref{traceweightlemmaeq2}. 
To prove the inequality, condition on a tuple of dimensions $j_i=\dim(F_i\cap W)$ of positive joint probability. 
Every automorphism of $W$ extends to one of $V$ preserving $W$ and hence permuting the admissible pairs. 
By transitivity on the $j_i$-spaces and independence under this coordinatewise conditioning, the tuple of traces is uniform on $\G{W}{j_1}\times\cdots\times\G{W}{j_s}$. 
If the numerator event is impossible, the conditional inequality is immediate. 
Otherwise, the families 
$$
\{F\cap W:F\in\mathcal A_i,\ \dim(F\cap W)=j_i\} \qquad(1\le i\le s) 
$$ 
are nonempty and $s$-cross-intersecting in $W$, since $W$ contains a member of $\mathcal A_{s+1}$. 
Thus, $1\le j_i\le h-m$, the upper bound following from disjointness. 
As $s(h-m)=(s-1)h$, induction gives at most $\prod_{i=1}^s\G{h-1}{j_i-1}$ distinct tuples of traces arising from this event. 
Exactly this many tuples in the full product contain $T$ in every coordinate. 
The numerator event implies that the tuple of traces belongs to the product of the trace families, whereas the denominator event is equivalent to every trace containing $T$. 
So, the conditional probabilities satisfy the desired inequality. 
Averaging them over the dimensions proves~\eqref{traceweightlemmaeq2}.

Now choose $W\in\mathcal S$ minimizing $\sum_{i=1}^s(1-\bm{t}_{\mathcal A_i}(W))^2$ and write 
$$
d_i=1-\bm{t}_{\mathcal A_i}(W), 
\qquad 
D=L\left(\frac1s\sum_{i=1}^s d_i^2\right)^{1/2}. 
$$ 
By Lemma~\ref{TransversalThmLemma}\textup{(2)}, $\G{n-1}{h-1}/|\mathcal S|\le\max\{1,1/x_{s+1}\}\le b^s$. 
Averaging over $\mathcal S$ and using part~\textup{(1)}, we obtain \begin{equation}\label{traceweightlemmaeq3} 
D^2 
\le \frac{L^2}{s|\mathcal S|}\sum_{i=1}^s \|\ind_{\Omega_h}-\bm{t}_{\mathcal A_i}\|^2 \le \frac1s\sum_{i=1}^s
\left[ \frac{b^s}{x_i}+\frac{\G{h}{1}-\G{k_i}{1}}{N_1-\G{k_i}{1}} \left(b^s-\frac{b^s}{x_i}\right)
\right] 
\le \max\{b^s,b^s/x_s\}. 
\end{equation} 
Indeed, since $k_i\le h<n$, each summand is a convex combination of $b^s/x_i$ and $b^s$, with the coefficient of $b^s$ at most $\G{h}{1}/N_1<q^{h-n}$. 
Using $b^{s-1}\le b^s/x_s\le\G{n-2m}{1}$ and $b<q^m$, we also obtain 
$$
D^2\le b^s/x_s+q^{h-n}b^s <(1+q^{h+m-n})\G{n-2m}{1} 
\le2(q^{h-m}-1)\le\frac{L^2}{2s}, 
$$ 
where the penultimate inequality follows from $n\le h+m$, $q\ge2$ and 
\[
(1+q^{h+m-n})\G{n-2m}{1} =\frac{q^{n-2m}+q^{h-m}-1-q^{h+m-n}}{q-1}. 
\] 
The last inequality uses $L\ge s+q^{h-m}-1\ge2\sqrt{s(q^{h-m}-1)}$. 
It follows that $\sum_i d_i^2=sD^2/L^2<1/2$. For this fixed sum of squares, even when negative coordinates are allowed, $\prod_i(1-d_i)$ is minimized when all $d_i=D/L$. 
Indeed, for fixed $u^2+v^2<1/2$, the identity $$ 2(1-u)(1-v)=1-u^2-v^2+(1-u-v)^2 $$ shows that the minimum occurs only at $u=v\ge0$, since $u+v\le\sqrt{2(u^2+v^2)}<1$. 
All factors are positive, so this holds for every pair at a minimum.

Combining this with~\eqref{traceweightlemmaeq2} gives $b(1-D/L)\le1-L^{-1}$. 
Since $b<q^m$, we get \begin{equation}\label{traceweightlemmaeq4} 
D\ge1+(1-b^{-1})(L-1) >
1+(1-b^{-1})\sum_{j=1}^{s-1}b^j=b^{s-1}. 
\end{equation} 
As $s\ge2$, we have $D^2>b^s$. 
Thus,~\eqref{traceweightlemmaeq3} gives $D^2\le b^s/x_s\le q^{h-m}-1$. 
Since $x_s\ge x_{s+1}\ge b^{-s}$, we have $D^2\le b^s/x_s\le b^{2s}$, so $1<D^{1/s}\le b<q^m$. 
Also, $2D\le1+D^2\le q^{h-m}$. 
Rearranging~\eqref{traceweightlemmaeq4} and using $1-b^{-1}\ge1-D^{-1/s}>0$, we obtain 
$$
L-1\le\frac{D-1}{1-b^{-1}} \le\frac{D-1}{1-D^{-1/s}}
=\sum_{j=1}^s D^{j/s} < \sum_{j=1}^{s-2}q^{jm}+2D\le L-1,
$$ 
where the strict inequality uses $D^{1/s}<q^m$ for the first $s-2$ terms and $D^{(s-1)/s}<D$ for the penultimate term. 
When $s=2$, the sum $\sum_{j=1}^{s-2}q^{jm}$ is empty. 
This contradiction completes the induction.
\end{proof}

We are now ready to prove the main results of this paper.

\begin{proof}[Proof of {\bf Theorem~\ref{maintheorem}}]
Suppose that 
$\prod_{i=1}^r|\F_i|
\ge \prod_{i=1}^r\G{n-1}{k_i-1}.
$
Then, every $\F_i$ is nonempty, and Lemma~\ref{traceweightlemma} gives 
$|\F_i|=\G{n-1}{k_i-1}$ for every $i$, 
so equality holds in~\eqref{maintheoremeq}.

Since $\F_1,\ldots,\F_r$ are $r$-cross-intersecting, every member of $\F_r$ is a common transversal to $\F_1,\ldots,\F_{r-1}$. Moreover, the assumption $rk_1\le(r-1)n$ implies 
$$
k_r\le k_1\le(r-1)(n-k_1)\le\sum_{i=1}^{r-1}(n-k_i).
$$ 
Since $|\F_r|=\G{n-1}{k_r-1}$, it follows from the equality case of Theorem~\ref{TransversalThm} that there is a $T\in\Omega_1$ such that 
$ 
\F_i=\{F\in\Omega_{k_i}:T\le F\}$ for every $1\le i\le r$. 
Conversely, if there is a $T\in\G{V}{1}$ such that $\F_i=\{F\in\G{V}{k_i}:T\le F\}$ for every $i=1,\ldots,r$, then the families $\F_i$ are $r$-cross-intersecting and attain~\eqref{maintheoremeq}.
The proof is completed.  
\end{proof}

\section{Concluding remarks}\label{RemarkSection}

In this paper, we prove that if $r\ge3$, $(r-1)n\ge rk_1$ and the families $\F_1,\ldots,\F_r$ are $r$-cross-intersecting, then
$$ \prod_{i=1}^r|\F_i|\le\prod_{i=1}^r\G{n-1}{k_i-1} .
$$
Equality holds if and only if there is $T\in\Omega_1$ such that $\F_i=\{F\in\G{V}{k_i}:T\le F\}$ for every $i$.
Together with the two-family theorem of Suda and Tanaka~\cite[Theorem~1.1]{ST2014},
we prove the product conjecture of Frankl and Tokushige~\cite[Conjecture~8.1]{FT2016} and the recent conjecture of Shimizu and Tokushige~\cite[Conjecture~2]{ST2026}.

A natural next step is to determine the maximum product of the sizes of $r$-cross $t$-intersecting families of subspaces.
Let $r\ge2$ and $n>k_1\ge\cdots\ge k_r\ge t\ge1$.
Families $\F_i\subseteq\G{V}{k_i}$ $(1\le i\le r)$ are called \emph{$r$-cross $t$-intersecting} if $\dim(F_1\cap\cdots\cap F_r)\ge t$ for every $F_1\in\F_1,\ldots,F_r\in\F_r$.
For a fixed $T\in\G{V}{t}$, the families $\F_i=\{F\in\G{V}{k_i}:T\le F\}$ attain the product $\prod_{i=1}^r\G{n-t}{k_i-t}$.
Cao, Lu, Lv and Wang~\cite[Theorem~1.1]{CLLW} proved that this is the maximum and that every maximizing tuple has this form when $n\ge k_1+k_2+t+1$.
Wen and Lv~\cite[Theorem~1.1]{WL} reduced the dimension requirement to $n\ge k_1+k_r+1$ for $q>2$ and $n\ge k_1+k_r+2$ for $q=2$.
For $r\ge3$, Li, Lv and Wen~\cite[Theorem~1.1]{LLW} obtained the same conclusion under the alternative condition $n\ge r(k_1+t)/(r-1)+1$.
In the special case $t=1$ and $r\ge3$, Theorem~\ref{maintheorem} determines the maximum and all maximizing tuples whenever $(r-1)n\ge rk_1$.
For fixed $q,r,t,k_1,\ldots,k_r$ with $t\ge2$, what is the least integer $n_0>k_1$ such that this construction maximizes the product for all $n\ge n_0$?

~

\subsection*{Declaration of AI use}
Over the past two months, the authors used AI tools, including GPT-6.2 Astra, to test their ideas such as the spectral method and Boolean function analysis, 
to overcome proof challenges, 
and to assist in revising the manuscript.
All mathematical results and proofs were independently reviewed and verified by the authors, who take full responsibility for the accuracy and content of this work.


\begin{thebibliography}{99}
	
	
\bibitem{CK} P. J. Cameron and C. Y. Ku,
Intersecting families of permutations,
\emph{European J. Combin.} \textbf{24} (2003), 881--890.




\bibitem{CLLW} M. Cao, M. Lu, B. Lv and K. Wang,
$r$-cross $t$-intersecting families for vector spaces,
\emph{J. Combin. Theory Ser. A} \textbf{193} (2023), 105688.




\bibitem{CLL} F. Chang, H. Liu and M. Liu,  Upper-shadow comparisons on the slice and the Frankl--Tokushige product conjectures,
arXiv:2607.21589v2 (2026).




\bibitem{CP} A. Chowdhury and B. Patk\'os,
Shadows and intersections in vector spaces,
\emph{J. Combin. Theory Ser. A} \textbf{117} (2010), 1095--1106.








\bibitem{E} D. Ellis,
Intersection problems in extremal combinatorics: theorems, techniques and questions old and new,
in \emph{Surveys in Combinatorics 2022}, London Math. Soc. Lecture Note Ser. \textbf{481}, Cambridge University Press, Cambridge, 2022, 115--173.




\bibitem{EKR} P. Erd\H{o}s, C. Ko and R. Rado,
Intersection theorems for systems of finite sets,
\emph{Quart. J. Math. Oxford Ser.~(2)} \textbf{12} (1961), 313--320.




\bibitem{FD} P. Frankl and M. Deza,
On the maximum number of permutations with given maximal or minimal distance,
\emph{J. Combin. Theory Ser. A} \textbf{22} (1977), 352--360.




\bibitem{FT2011} P. Frankl and N. Tokushige,
On $r$-cross intersecting families of sets,
\emph{Combin. Probab. Comput.} \textbf{20} (2011), 749--752.




\bibitem{FT2016} P. Frankl and N. Tokushige,
Invitation to intersection problems for finite sets, \emph{J. Combin. Theory Ser. A} \textbf{144} (2016), 157--211.




\bibitem{FW} P. Frankl and R. M. Wilson,
The Erd\H{o}s--Ko--Rado theorem for vector spaces,
\emph{J. Combin. Theory Ser. A} \textbf{43} (1986), 228--236.








\bibitem{H} W. N. Hsieh,
Intersection theorems for systems of finite vector spaces,
\emph{Discrete Math.}
\textbf{12} (1975), 1--16.




\bibitem{LLW} Y. Li, B. Lv and J. Wen,
On the Frankl--Tokushige conjecture and almost complete $r$-cross $t$-intersection theorems for vector spaces,
arXiv:2609.05848v1 (2026).



\bibitem{Lindzey} N. Lindzey,
Erd\H{o}s--Ko--Rado for perfect matchings,
\emph{European J. Combin.} \textbf{65} (2017), 130--142.




\bibitem{Lovasz} L. Lov\'asz,
\emph{Combinatorial Problems and Exercises},
2nd ed., North-Holland, Amsterdam, 1993.



\bibitem{ST2026} T. Shimizu and N. Tokushige,
A product theorem for $r$-cross intersecting families of subspaces,
arXiv:2608.28013v1 (2026).




\bibitem{ST2014} S. Suda and H. Tanaka, A cross-intersection theorem for vector spaces based on semidefinite programming, \emph{Bull. Lond. Math. Soc.} \textbf{46} (2014), 342--348.




\bibitem{WL} J. Wen and B. Lv,
On $r$-cross $t$-intersecting families for vector spaces with large product of sizes,
\emph{J. Combin. Theory Ser. A} \textbf{220} (2026),~106127.




\end{thebibliography}
\end{document}